\documentclass[a4paper, 11pt]{amsart}
\usepackage[english]{babel}
\usepackage{amsmath, amsthm, amssymb, color}
\usepackage[ruled,vlined]{algorithm2e}
\usepackage{booktabs}
\usepackage{array}
\usepackage{graphicx}

\SetKwFunction{LTwo}{LoewyLength2}
\SetKwFunction{Proc}{Process}
\SetKwFunction{DSub}{DenseSubmodules}
\SetKwFunction{SAdjoin}{$\mathscr{S}$Adjoin}
\SetKwProg{ProcDef}{procedure}{}{end}

\usepackage{lineno}
\usepackage{mathrsfs}
\newcommand{\edit}[1]{#1}
\newcommand{\editcolor}{}
\newenvironment{edited}{\par}{\par}
\newcommand{\nedit}[1]{#1}

\newcommand{\rcolor}{}
\newcommand{\cedit}[1]{#1}
\newenvironment{redited}{\par\rcolor\everypar{\rcolor}}{\par}

\usepackage{float}
\usepackage{xcolor}

\usepackage[inline,shortlabels]{enumitem}
\usepackage
[pagebackref]
{hyperref}
\hypersetup{
 colorlinks=true,
 linkcolor=blue,
 filecolor=blue,
 urlcolor=blue,
 citecolor=blue,
}

\usepackage{amsmath}
\usepackage{url}
\usepackage{bm}
\usepackage{soul}
\usepackage[a4paper]{geometry}
\usepackage{booktabs}

\numberwithin{equation}{section}

\newtheorem{theorem}{Theorem}[section] 
\newtheorem{lemma}[theorem]{Lemma} 
\newtheorem{proposition}[theorem]{Proposition}

\newtheorem{definition}[theorem]{Definition}

\theoremstyle{definition}
\newtheorem{remark}[theorem]{Remark}

\newcommand{\Soc}{{\rm Soc}}
\newcommand{{\BB}}{{black-box}}

\newcommand{\GF}{\mathrm {GF}}
\newcommand{\GL}{\mathrm{GL}}
\newcommand{\SL}{\mathrm{SL}}

\newcommand{\LL}{\mathrm{PSL}}

\newcommand{\cS}{\mathscr{S}}
\newcommand{\cI}{\mathcal{I}}

\newcommand{\J}{{\mathrm J}}
\newcommand{\tr}{{\rm tr}}
\newcommand{\End}{{\rm End}}
\newcommand{\Hom}{{\rm Hom}}
\newcommand{\Ext}{{\rm Ext}}
\newcommand{\diag}{{\rm diag}}

\makeatletter
\@namedef{subjclassname@2020}{%
	\textup{2020} Mathematics Subject Classification}
\date{Last revision \today}
\makeatother

\begin{document}


\title{
Constructing a dense set of submodules}

\author{C.R.\ Leedham-Green}
\address[C.R.\ Leedham-Green]{
School of Mathematical Sciences,
Queen Mary,
University of London,
London E1 4NS,
United Kingdom}
\email{c.r.Leedham-Green@qmul.ac.uk}

\author[E.A.\ O'Brien]{E.A.\ O'Brien}
\address[E.A.\ O'Brien]{
Department of Mathematics, 
University of Auckland,
Private Bag 92019,
Auckland, 
New Zealand
}
\email{e.obrien@auckland.ac.nz}

\makeatletter
\@namedef{subjclassname@2020}{
 \textup{2020} Mathematics Subject Classification}
\makeatother


\thanks{
O’Brien was supported by the Marsden Fund of New Zealand Grant 23-UOA-080
and by a Research Award of the Alexander von Humboldt Foundation.
We thank Derek Holt for providing additional functions
to supplement his existing cohomology code in {\sc Magma} and for 
his generous guidance on how to use the machinery. 
}

\begin{abstract} 
We present an algorithm that takes as input a generating set for a 
subgroup $G$ of $\GL(d,q)$ and returns a set of $G$-submodules
that is dense in the set of all $G$-submodules of the natural module.
The algorithm uses cohomology for modules of Loewy length 2, 
and these provide the base case of a recursion. 
Our implementation in {\sc Magma} is publicly available.
\end{abstract}

\maketitle

\section{Introduction}\label{intro}
Throughout the paper, $G$ denotes a given subgroup of $\GL(d,q)$, 
and $V$ is
the underlying vector space as $G$-module. \edit{For a $\GF(q)G$-module $U$, let $\J(U)$
denote its Jacobson radical, and define $\J^0(U)=U$ and $\J^i(U)=\J(\J^{i-1}(U))$ for
$i>0$.}

If $H\le\GL(V)$, then let ${\mathcal M}_V(H)$ denote the set of $H$-submodules 
of $V$. If $\cS$ is a set of subspaces of $V$, then 
let ${\mathcal G}_V(\cS)$ denote the intersection of the
stabilisers in $\GL(V)$ of the subspaces in $\cS$.  
Now $H\le{\mathcal G}_V({\mathcal M}_V(H))$,
and $\cS\subseteq {\mathcal M}_V({\mathcal G}_V(\cS))$.  
The \emph{closure} of a set $\cS$ of submodules of $V$ is ${\mathcal M}_V({\mathcal G}_V(\cS))$, and
$\cS$ is \emph {closed} if it is equal to its closure.  If its closure is ${\mathcal M}_V(G)$, then $\cS$ is \emph{dense}.
Similarly, if $K \le \GL(V)$, then the \emph{closure} of $K$ is ${\mathcal G}_V({\mathcal M}_V(K))$, and $K$ is \emph{closed} if
it is equal to its closure.
If $W$ is a $G$-submodule of $V$, then a set of $G$-submodules of $W$ is
\emph{dense in $W$} if it is dense when $W$ replaces $V$, and we
write ``dense in $V$'' for ``dense in the set of $G$-submodules of $V$''.

We present an algorithm that takes as input a subgroup $G$ of 
$\GL(V)$ and returns
a dense subset $\cS$ of the set of all $G$-submodules of $V$, together with the closure of $G$.

The number of elements in an irredundant dense set of submodules of 
$V$ is bounded above by the maximal length of a proper chain of subgroups 
of $\GL(V)$, and hence is bounded by a polynomial in $d$ and $\log q$.
Clearly, a generating set for the lattice of $G$-submodules of $V$ is
dense in $V$, but a dense set of submodules of $V$ may be much smaller. 
For example, if $V$ is the direct sum of two isomorphic
absolutely irreducible submodules of $V$, then every minimal generating 
set for the lattice of $G$-submodules has cardinality $q+1$, 
but we construct a dense set of submodules of $V$ of cardinality $3$. 
For related results, see \cite{Czedli}.

The problem of finding explicitly a dense set of $G$-submodules 
of $V$ appears to be hard. 
Recall that the {\it Loewy length} of $V$ is the 
smallest integer  
$\ell$ such that $\J^{\ell}(V)= \langle0\rangle$.
Our principal contribution is to the case of Loewy length at most 2.
Our algorithm is very effective when $V$ is semi-simple. 
If the Loewy length of $V$ is 2, then \edit{cohomology allows us to visit only the
$G$-submodules that correspond to solutions of a system of
bilinear equations
over $\GF(q)$. These solutions} can be found by linear algebra, 
at a cost polynomial in $d$,
$\log q$ and the number of points of a certain projective space
(see Section~\ref{homogeneous}), but this number, and the number of 
solutions, may be exponential in $d$.  

We see no way of extending these techniques to the case when $V$ has
Loewy length greater than 2, for example by using higher cohomology
groups, except by basing a recursion on submodules of Loewy
length at most 2.
The algorithm faces an exponential
bottleneck if the recursion encounters a submodule $U$ of $V$ such that 
$U/\J(U)$ has a homogeneous component that is reducible.
In our experiments this bottleneck was rarely a problem, 
and the recursion was
effective for modules of larger Loewy length; see Section~\ref{implement}.

The algorithm presented here may be regarded as the reverse of
one presented by Schwingel in her PhD thesis~\cite{Sch}.
There she describes a polynomial-time algorithm that 
takes as input a set of subspaces of $V$ and returns a
generating set for the subgroup of $\GL(V)$ consisting of those
elements that preserve each of these subspaces. 
The subgroup is obtained as the group of units of
the matrix algebra stabilising each subspace.

Our study is motivated by its potential contribution to solving the difficult problem
of constructing the intersection of two subgroups of $\GL(V)$. 
Existing general-purpose algorithms employ variations of ``backtrack", 
their complexity is exponential, and they have very limited range;
see \cite[\S 4.6]{Handbook} for a general discussion.
If $G$ and $H$ are closed subgroups of $\GL(V)$, then given dense subsets
$\cS(G)$ and $\cS(H)$ of the set of $G$-submodules, respectively
$H$-submodules, of $V$ one can, using \cite{Sch},
construct $G\cap H$ as the
subgroup of $\GL(V)$ that preserves every element of
$\cS(G)\cup\cS(H)$. More generally, if $G$ is a reducible subgroup of
$\GL(V)$, then finding a dense set of $G$-submodules of $V$ is a
first step in computing the intersection of $G$ with any other
subgroup of $\GL(V)$.

In Section \ref{semi-simple} we study the case where $V$ is semi-simple and 
in Section \ref{Loewylength2} the case where $V$ has Loewy length 2. 
In Section \ref{general} we consider the case of Loewy length greater than 2, 
and in Section \ref{implement}
we report on our publicly available implementation~\cite{GITPAGE}
of the algorithm in {\sc Magma}~\cite{Magma}.

\section{$V$ is semi-simple} \label{semi-simple}

Let $A$ be an irreducible $\GF(q)G$-module and $V=\oplus_{i=1}^mA_i$
and let $\phi_i$ be a $\GF(q)G$-isomorphism from $A$ to $A_i$.

Recall that the endomorphism ring $\End_G(A)$ is a finite field, 
the \emph{centralising field}
of $A$; let $\End_G(A)\cong\GF(q^e)$. So $A$ is absolutely irreducible if and only if
$e=1$. Assume that $e>1$, and take a $\GF(q)$-isomorphism of $\GF(q^e)$ onto $\End_G(A)$;
so there are $e$ possible choices of isomorphism.
This gives rise to an action of
$\GF(q^e)$ on $A$. Conjugation by $\phi_i$ now gives rise to an
action of $\GF(q^e)$ on $A_i$ and hence on $V$, and every
$\GF(q)G$-submodule of $V$ is also a $\GF(q^e)G$-submodule, so we
may refer to $G$-submodules of $V$ without specifying the ground field.

\begin{definition} \label{lambda}
With the above assumptions, but allowing $e=1$, let
$\lambda=(\lambda_1,\ldots,\lambda_m)\in\GF(q^e)^m$. Then
$[\lambda]=[\lambda_1,\ldots,\lambda_m]  =
\{\lambda_1a\phi_1+\cdots+\lambda_ma\phi_m: a\in A\}$.
\end{definition}

Clearly, if $\lambda \ne 0$, so $\lambda_i\ne 0 $ for some
$i$, then $[\lambda]$ is a minimal $G$-submodule of $V$, and every
minimal $G$-submodule of $V$ is of this form, and
$[\lambda_1,\ldots,\lambda_m]=[\mu_1,\ldots,\mu_m]$ if and only if
 $\mu_i=\nu\lambda_i$ for some non-zero $\nu$ in $\GF(q^e)$ and every $i$.

\begin{definition}
The subspaces $A_0,\ldots,A_m$ of $V$ are in \emph{general position}
if $V=\oplus_{i\ne j}A_i$ for all $j\in\{0,\ldots,m\}$.
\end{definition}

\noindent So, if $A_0= [\lambda]$, then
$\{A_0,\ldots,A_m\}$
are in general position if and only if $\lambda_i\ne 0$ for all $i$.
 
 \begin{lemma}\label{abs}
 Let $A$ be absolutely irreducible. With the above notation, if $A_0,
 \ldots,A_m$ are in general position, then $\{A_0,\ldots,A_m\}$ is
 dense in the set of all $G$-submodules of $V$. 
Moreover, if $K$ is the closure of $G$,
then $K$ acts faithfully as $\GL(A_i)$ on each of the modules $A_i$.
\end{lemma}

\begin{proof}
Let $A_0=[\lambda]$. Replacing each $\phi_i$ by $\lambda_i\phi_i$, we may assume that
$A_0=[1,\ldots,1]$.
Take a basis for $A_0$ and use the isomorphisms $\phi_i$ to construct
a basis for $V$. Since $K$ preserves $A_i$ for $i>0$, its elements are
block diagonal matrices of the form 
$(C_1,\ldots,C_m)$ for $C_i\in\GL(d/m,q)$. Since
$K$ preserves $A_0$, it follows that $C_1 = C_2 = \cdots = C_m$. 
Hence $K$ is isomorphic to a single copy
of $\GL(d/m,q)$ acting diagonally on $V$, as this group preserves every 
minimal $G$-submodule $[\lambda]$
of $V$ and so preserves every $G$-submodule of $V$, as required. 
\end{proof}

\begin{lemma}\label{nonabs}
Let $A$ be irreducible, but not absolutely irreducible, with
$\End_G(A)\cong\GF(q^e)$, where $e>1$. Let $A_0=[1,\ldots,1]$ and
$A_{m+1}=[1,\ldots,1,\omega]$ where $\omega$ is a primitive element of $\GF(q^e)$.
Now $\{A_0,\ldots,A_{m+1}\}$ is dense in the set of all $G$-submodules of $V$.
\end{lemma}

\begin{proof}
\edit{If $m=1$, then $V$ is irreducible and there is nothing to prove; so let $m\ge2$.}
As in the absolutely irreducible case, the group $K$ of all elements of
$\GL(V)$ that preserve $A_i$ for all $i \in \{0,\ldots, m\}$ is 
naturally isomorphic
to $\GL(d/m,q)$ acting as a block diagonal matrix. The condition that
such a matrix $\diag(C,\ldots,C)$ should preserve $A_{m+1}$ is the
condition that $C$ should commute with $\omega$. So $K$ is a copy of
$\GL(d/(me),q^e)$ acting diagonally. Thus $K$ preserves all
$G$-submodules of the form $[\lambda]$ for $\lambda\in\GF(q^e)^{m}$
and hence all $G$-submodules of $V$, as required.
\end{proof}

\begin{lemma}\label{notabs}
With the notation of Lemma~$\ref{nonabs}$ and its proof\edit{, and $m\ge2$}, the $G$-modules
$A_i$ are isomorphic as $K$-modules, and $\End_K(A_i)\cong\GF(q^e)$.
\end{lemma}

\begin{proof}
This follows from the given structure of $K$.
\end{proof}

\begin{remark}\label{rem:dense}
Let $W$ be a $G$-submodule of $V$, and let $\cS$ be a dense set of submodules of $W$. If
$W/\J(W)$ is reducible, then $W$ is the sum of the elements of $\cS$. For, otherwise, these all
lie in a maximal submodule $M$ of $W$. Let $X\ne M$ be a maximal submodule of $W$; then
$X\not\le M$, and some element of $\GL(W)$ fixes $M$ pointwise but does not preserve $X$,
so $\cS$ is not dense. If $W/\J(W)$ is irreducible, then every proper submodule of $W$ lies
in $\J(W)$, so the set consisting of $\J(W)$ and a dense set of submodules of $\J(W)$ is
dense in $W$, but its elements do not sum to $W$. In this case we adopt the convention that a dense set of
submodules of $W$ contains $W$. Thus, in either case, every element of $\GL(V)$ that
preserves each element of $\cS$ also preserves $W$. This matters when a dense set of
submodules of $W$ is used as part of a set of submodules of $V$; in
Lemma~\ref{semisimple}, for example, the homogeneous components $H_i$ must themselves be
preserved.
\end{remark}

We now turn to the general case with $V$ semi-simple.

\begin{lemma}\label{semisimple}
Let $V$ be a semi-simple $G$-module, and let $H_1,\ldots,H_t$ be its homogeneous
components. For each $i$ let $\cS_i$ be dense in $H_i$,
with $\cS_i=\{H_i\}$ if $H_i$ is irreducible.
Then $\cS :=\cup_i\cS_i$ is dense in the
set of $G$-submodules of $V$.
\end{lemma}

\begin{proof}
Let $K$ be a subgroup of $\GL(d,q)$ that preserves every element of
$\cS$. 
\edit{By Remark~\ref{rem:dense}}, the
homogeneous components $H_i$ are all $K$-invariant. But every
$G$-submodule of $V$ is of the form $\oplus_iB_i$, where $B_i\le H_i$.
The result follows.
\end{proof}

A \emph{section} of a $G$-module $V$ is a quotient
$N_1/N_2$, where $N_2\le N_1$ are $G$-submodules of $V$.
We use the following observation several times in Section~\ref{Loewylength2}.

\begin{lemma}\label{sections}\editcolor Let $V$ be a homogeneous semi-simple $G$-module, with
irreducible constituent $A$, and let $L$ be a subgroup of $\GL(V)$
that preserves every $G$-submodule of $V$. If $V$ is 
reducible or $A$ is
absolutely irreducible, then every $G$-homomorphism from one
section of $V$ to another is an $L$-homomorphism.
\end{lemma}

\begin{proof}\edit{If $V$ is irreducible, then $A$ is absolutely irreducible, so
$\End_G(V)$ consists of scalars, and $L$ centralises it. Otherwise\edit{,} $L$ centralises
$\End_G(V)$ by the proofs of Lemmas~\ref{abs} and~\ref{nonabs}, since $V$ has at least two
irreducible summands.}
Let $N_1/N_2$ and $N_3/N_4$ be sections of $V$, and let $f$ be a $G$-homomorphism
from $N_1/N_2$ to $N_3/N_4$. Choose $G$-complements $P$
to $N_2$ in $N_1$, $R$ to $N_4$ in $N_3$, and $P'$ to $P$ in $V$. The natural maps
from $P$ to $N_1/N_2$ and from $R$ to $N_3/N_4$ are isomorphisms of $L$-modules, since
all the modules involved are $L$-invariant. Let $\phi\in\End_G(V)$ vanish on $P'$ and
agree on $P$ with the map $P\to R$ corresponding to $f$. Since $L$ commutes with
$\phi$ and preserves $P$ and $R$, it follows that $f$ is an $L$-homomorphism.
\end{proof}

\section{$V$ has Loewy length 2}\label{Loewylength2}
Suppose that $V$ has Loewy length $2$, so $\J(V)$ is semi-simple.
We first state the following lemma, which is used 
several times in this section, and then consider various cases.

\begin{lemma} \label{3.3}
Let $\cS$ be a set of $G$-submodules of $V$ whose closure contains
every $G$-submodule of $\J(V)$, and every $G$-submodule of $V$ that
contains $\J(V)$, and every $G$-submodule $W$ of $V$ such that
$(W+\J(V))/\J(V)$ is irreducible and $W\cap\J(V)$ is a maximal
submodule of $\J(V)$. Then $\cS$ is dense in $V$.
\end{lemma}

\begin{proof}Let $K$ be the subgroup of $\GL(V)$ consisting of those elements that
preserve every element of $\cS$, and write $J=\J(V)$. It suffices to prove that $K$
preserves every $G$-submodule $W$ of $V$ that neither contains nor is contained in $J$.

First, $W/(W\cap J)\cong(W+J)/J$ is semi-simple, so it is a direct sum of irreducible
submodules $A_k$. Let $W_k$ be the inverse image of $A_k$ in $W$. Then $(W_k+J)/J$ is
irreducible, and $W=\sum_k W_k$, since each $W_k$ contains $W\cap J$. So we may assume
that $(W+J)/J$ is irreducible.

Secondly, let $X$ be a maximal submodule of $J$ that contains $W\cap J$. Then
$(W+X+J)/J=(W+J)/J$ is irreducible, and $(W+X)\cap J=X+(W\cap J)=X$ is a maximal
submodule of $J$. Let $W'$ be the intersection of the modules $W+X$ for all such $X$.
Then $W\le W'$, and $W'$ and $W$ have the same image modulo $J$. Since $J$ is
semi-simple, $W\cap J$ is the intersection of the maximal submodules of $J$ that contain
it, so $W'\cap J=W\cap J$. Hence $W'=W$. \edit{Each $W+X$ is $K$-invariant by hypothesis, since
$(W+X+J)/J$ is irreducible and $(W+X)\cap J=X$ is a maximal submodule of $J$; so $W$ is
$K$-invariant.}
\end{proof}

\subsection{$V/\Soc(V)$ is irreducible}\hfill

Throughout this subsection, $V/\Soc(V)$ is irreducible; so
$V=X\oplus W$ where $X$ is indecomposable and reducible and $W$ is semi-simple\edit{, possibly zero}.
These properties determine $X$ and $W$ up to isomorphism; we fix one such decomposition.
Also $\cS$ denotes a dense set of
submodules of $\Soc(V)$.  

\begin{lemma}\label{lemma-a}
If no submodule of $\Soc(V)/\J(V)$ is isomorphic to $V/\Soc(V)$, 
then $\cS\cup \{X\}$ is dense in $V$.
\end{lemma}

\begin{proof}
Let $K$ be the intersection of the stabilisers in $\GL(V)$ of every element of $\cS\cup\{X\}$.
Let $U$ be a $G$-submodule of $V$.  We prove that $K$ preserves $U$.
It may be assumed that $U$ is not contained in $\Soc(V)$, so $U+\Soc(V)=V$.
Since $X$ is indecomposable of Loewy length 2, $\Soc(X)=\J(X)$: a simple submodule $S$ of $X$
not contained in $\J(X)$ would satisfy $X=S\oplus M$ for a maximal submodule $M$ of $X$
containing $\J(X)$ but not $S$. Also $\J(V)=\J(X)$ and $\Soc(V)=\J(X)\oplus W$, so
$\Soc(V)/\J(V)\cong W$ and $V/\Soc(V)\cong X/\J(X)$.
Let $\rho_X$ and $\rho_W$ be the projections of $V=X\oplus W$ onto $X$ and $W$.
Since $U+\Soc(V)=V$ and $\rho_X(\Soc(V))=\J(X)$, it follows that $\rho_X(U)+\J(X)=X$.
If $\rho_X(U)$ were a proper submodule of $X$, then it would lie in a maximal
submodule $M$ of $X$; but $\J(X)\le M$, so $\rho_X(U)+\J(X)\le M<X$, a contradiction.
Hence $\rho_X(U)=X$, and so $\rho_X(\J(U))=\J(\rho_X(U))=\J(X)$. But $U/(U\cap X)\cong \rho_W(U)$ is semi-simple, so $\J(U)\le X$,
and hence $\J(X)=\J(U)\le U$. Now $(U\cap X)/\J(X)$ is a submodule of the irreducible
module $X/\J(X)$. If $U\cap X=\J(X)$, then $U/\J(X)$ is the graph of a non-zero
$G$-homomorphism from $X/\J(X)$ to $W/(U\cap W)$, so $V/\Soc(V)$ is isomorphic to a submodule of
$\Soc(V)/\J(V)$, contrary to hypothesis. So $X\le U$, and $U=X\oplus(U\cap W)$.
Now $X$ is $K$-invariant, and so is $U\cap W$, since it is a $G$-submodule of $\Soc(V)$ and $\cS$ is dense in $\Soc(V)$\edit{; see Remark~\ref{rem:dense}}.
So $U$ is $K$-invariant.
\end{proof}

Now suppose that some $G$-submodule $B$ of $\Soc(V)$ that is not contained in $\J(V)$ is isomorphic to $V/\Soc(V)$.  

Let $\theta\in\Hom_G(V/\Soc(V),B)$
be non-zero, and let $X_0=\{x+x\pi\theta:x\in X\}$ where $\pi$ is the projection of $V$ onto $V/\Soc(V)$.
\edit{Let $\omega$ be a primitive element of the centralising field $\End_G(B)$, and let
$X_1=\{x+x\pi\theta\omega:x\in X\}$.}

\begin{lemma}
With the above assumptions and notation, 
$\cS\cup\{X,X_0\}$ is dense in $V$ \edit{if $B$ is absolutely irreducible, and
$\cS\cup\{X,X_0,X_1\}$ is dense in $V$ otherwise}.
\end{lemma}

\begin{proof}Let $K$ be the intersection of the stabilisers in $\GL(V)$ of the elements of
$\cS\cup\{X,X_0\}$\edit{, or of $\cS\cup\{X,X_0,X_1\}$ if $B$ is not absolutely irreducible},
and for a submodule $Y\ge\J(V)$ of $V$ write $\overline Y=Y/\J(V)$.
Since $\cS$ is dense in $\Soc(V)$, every $G$-submodule of $\Soc(V)$, in particular $\J(V)$,
is $K$-invariant\edit{, by Remark~\ref{rem:dense}}. So $K$ acts on $V/\J(V)=\overline X\oplus\overline{\Soc(V)}$, and every
$G$-submodule of $\overline{\Soc(V)}$ is $K$-invariant. Recall from the 
proof of Lemma \ref{lemma-a}
that $\J(V)=\J(X)$ and $\overline X\cong V/\Soc(V)\cong B$. Let $S_B$ be the
homogeneous component of $\overline{\Soc(V)}$ of type $B$; it contains $\overline{B+\J(V)}\cong B$.
The modules $\overline X$, $\overline{B+\J(V)}$ and $\overline{X_0+\J(V)}$ are
$K$-invariant, and the last is the graph of the $G$-isomorphism $\overline\theta$ from
$\overline X$ to $\overline{B+\J(V)}$ induced by $\theta$; so $\overline\theta$ is a
$K$-isomorphism. \edit{If $B$ is not absolutely irreducible, then similarly
$\overline{X_1+\J(V)}$ is the graph of $\overline\theta\omega$, so $\overline\theta\omega$ is a
$K$-homomorphism, and hence so is $\omega=\overline\theta^{-1}\overline\theta\omega$; thus $K$
centralises $\End_G(\overline{B+\J(V)})$.}

Let $U$ be a $G$-submodule of $V$ that is not contained in $\Soc(V)$. As in the proof of Lemma \ref{lemma-a},
$\J(V)=\J(X)\le U$, and $\overline U$ projects onto $\overline X$.
Since $V/\J(V)$ is semi-simple, $\overline U=\Gamma\oplus(\overline U\cap\overline{\Soc(V)})$,
where $\Gamma$ is the graph of a $G$-homomorphism $\phi$ from $\overline X$ to
$\overline{\Soc(V)}$, whose image lies in $S_B$. \edit{Now $\overline\theta^{-1}\phi$ is a $G$-homomorphism between submodules of $S_B$.
We show that it is a $K$-homomorphism.
If $S_B$ is reducible or $B$ is absolutely irreducible, then this follows from
Lemma~\ref{sections}.
Otherwise\edit{,} $S_B=\overline{B+\J(V)}$ is irreducible, so $\overline\theta^{-1}\phi$ lies in
$\End_G(\overline{B+\J(V)})$, which $K$ centralises, as shown above.
Since $\overline\theta$ is a $K$-isomorphism, $\phi$ is a $K$-homomorphism, and so $\Gamma$
is $K$-invariant.
Since $\overline U\cap\overline{\Soc(V)}$ is also $K$-invariant, so is $U$.}
\end{proof}

\subsection {$\J(V)$ is irreducible} \hfill

In this subsection we assume that $\J(V)$ is irreducible and $V/\J(V)$ is reducible.
For if $V/\J(V)$ is irreducible, then $\J(V)=\Soc(V)$.

\begin{lemma}
Set $\cS$ to be the union of \edit{a dense set of submodules of $\Soc(V)$}
with the set of inverse images under the projection of $V$ 
onto $V/\J(V)$ of a dense set of
submodules of $V/\J(V)$.
Then $\cS$ is dense in the set of $G$-submodules of $V$.
\end{lemma}
\begin{proof}
\edit{Let $K$ be the subgroup of $\GL(V)$ that preserves every element of $\cS$, and let $U$
be a $G$-submodule of $V$. Since $\J(V)\le\Soc(V)$, every $G$-submodule of $\Soc(V)$, in
particular $\J(V)$, is $K$-invariant by Remark~\ref{rem:dense}; so $K$ acts on $V/\J(V)$ and preserves every
$G$-submodule of $V/\J(V)$. Hence if $U$ contains $\J(V)$, then $U$ is $K$-invariant. Otherwise\edit{,} $\J(U)\le\J(V)$, and $\J(U)\le U$ does not
contain $\J(V)$. Since $\J(V)$ is irreducible, $\J(U)=0$, so $U$ is semi-simple, and hence
$U\le\Soc(V)$. So again $U$ is $K$-invariant.}
\end{proof}

\subsection{$V/\J(V)$ and $\J(V)$ are homogeneous}\label{homogeneous}\hfill

Let $V/\J(V) =
\bigoplus_{i=1}^m A_i$ and $\J(V) = \bigoplus_{j=1}^n B_j$, where
$\varphi_i \colon A \to A_i$ and $\psi_j \colon B \to B_j$ are
$G$-module isomorphisms for irreducible $G$-modules $A$ and $B$.
We may assume from the previous two subsections that $m>1$ and $n>1$:
if $m=1$, then $\Soc(V)=\J(V)$ is a maximal submodule of $V$.

A dense set $\cS(V)$ of $G$-submodules of $V$ is built up as follows.
\edit{Since $\J(V)$ and $V/\J(V)$ are homogeneous, Lemmas~\ref{abs} and~\ref{nonabs} give
dense sets of their submodules. Let $\cS(\J(V))$ be such a dense set for $\J(V)$. Let
${\mathcal T}$ be the one for $V/\J(V)$ with respect to} the decomposition $V/\J(V)=A_1\oplus\cdots\oplus A_m$ and the isomorphisms $\varphi_i$
fixed above: it consists of the summands $A_1,\ldots,A_m$, the module
$A_0=[1,\ldots,1]$, and, if $A$ is not absolutely irreducible, the module
$A_{m+1}=[1,\ldots,1,\omega]$. Let $\pi$ be the projection of $V$ onto $V/\J(V)$, and let
$\pi^{-1}({\mathcal T})=\{\pi^{-1}(X):X\in{\mathcal T}\}$ be the set of inverse images of
the elements of ${\mathcal T}$. Initially, $\cS(V)=\cS(\J(V))\cup\pi^{-1}({\mathcal T})$.

Since Ext is an additive bifunctor\edit{,} we deduce the following lemma, where
if $X$ and $Y$ are $\GF(q)G$-modules, then 
we write $\Ext(X,Y)$ or $\Ext_G(X,Y)$ for $\Ext_{\GF(q)G}^1(X,Y)$.

\begin{lemma}\label{extsum}
With the running notation, let $F_1=\End_G(A)$ and $F_2=\End_G(B)$ be the
centralising fields of $A$ and $B$, where we allow the possibility that these
fields are simply $\GF(q)$, 
and write $F_1=\GF(q^{e_1})$ and $F_2=\GF(q^{e_2})$. 
The action of these fields induces the
structure of an $F_1\otimes_{\GF(q)} F_2$-module on $\Ext(A,B)$ and on
$\Ext(V/\J(V), \J(V))$. The natural inclusion maps of $A_i$ into
$V/\J(V)$ and of $B_j$ into $\J(V)$, and the natural projection maps
of $V/\J(V)$ onto $A_i$ and of $\J(V)$ onto $B_j$, give rise to an
explicit isomorphism of $\Ext(V/\J(V), \J(V))$ onto
$\oplus_{i=1,j=1}^{m,n}\Ext(A_i,B_j)$, this isomorphism preserving the
actions of $F_1$ and $F_2$.
\end{lemma}

Now $V$, as an extension of $\J(V)$ by $V/\J(V)$, gives rise to
$\alpha \in \Ext(V/\J(V), \J(V))$, so $\alpha$ may be written
as an $m\times n$ array $(\alpha_{ij})$ of elements of
$\Ext(A_i,B_j)$.

In the following we use the notation  $[\lambda]$ and $[\mu]$ as 
in Definition~\ref{lambda}, applied to $V/\J(V) = \bigoplus_{i=1}^m A_i$ 
and $\J(V) = \bigoplus_{j=1}^n B_j$ respectively. \nedit{We regard $\lambda$ and $\mu$
as row vectors, and write $x^\tr$ for the transpose of a matrix $x$.}

For non-zero $\lambda\in F_1^m$ and $\mu\in F_2^n$, let $W_\lambda$ be the inverse image of
$[\lambda]$ under the projection of $V$ onto $V/\J(V)$, and let $[\mu]^\perp$ be the
kernel of the $G$-homomorphism from $\J(V)$ onto $B$ given by
$$b_1\psi_1+\cdots+b_n\psi_n\mapsto\sum_j\mu_jb_j;$$ 
equivalently, $[\mu]^\perp$ is the sum
of the modules $[\nu]$ with $\sum_j\mu_j\nu_j=0$. So $[\mu]^\perp$ is a maximal submodule
of $\J(V)$, and $\J(V)/[\mu]^\perp\cong B$. Every irreducible submodule of $V/\J(V)$ is
$[\lambda]$ for some $\lambda$, and every maximal submodule of $\J(V)$ is $[\mu]^\perp$ for
some $\mu$. \edit{Define a \emph{$(\lambda,\mu)$-module} to be a $G$-submodule $U$ of $V$
with $(U+\J(V))/\J(V)=[\lambda]$ and $U\cap\J(V)=[\mu]^\perp$.}

\begin{lemma}\label{split}Let $\lambda\in F_1^m$ and $\mu\in F_2^n$ be non-zero. The module $W_\lambda/[\mu]^\perp$ is
an extension of $\J(V)/[\mu]^\perp\cong B$ by $[\lambda]\cong A$\edit{. Its class} in
$\Ext_G(A,B)$ is $\lambda(\alpha_{ij})\mu^\tr$. The $(\lambda,\mu)$-modules are the inverse
images in $W_\lambda$ of the $G$-complements to $\J(V)/[\mu]^\perp$ in $W_\lambda/[\mu]^\perp$.
\edit{There} is a $(\lambda,\mu)$-module if and only if $\lambda(\alpha_{ij})\mu^\tr=0$; if so,
then the $(\lambda,\mu)$-modules form a single orbit under $\Hom_G(A,B)$, acting regularly.
\end{lemma}

\begin{proof}The extension $W_\lambda/[\mu]^\perp$ is obtained from $V$ by restricting to $[\lambda]$ and
passing to the quotient of $\J(V)$ by $[\mu]^\perp$, so its class is
$\lambda(\alpha_{ij})\mu^\tr$ by \edit{Lemma~\ref{extsum}}. A $G$-submodule $U$ with
$[\mu]^\perp\le U\le W_\lambda$ is a $(\lambda,\mu)$-module if and only if
$U/[\mu]^\perp$ is a complement to $\J(V)/[\mu]^\perp$ in $W_\lambda/[\mu]^\perp$. A complement
exists if and only if the extension splits, and the complements form a single orbit
under $\Hom_G(A,B)$, acting regularly.
\end{proof}

In particular, if $A\not\cong B$, then there is at most one $(\lambda,\mu)$-module;
if $A\cong B$, then there are none or $q^e$ of them, where $\End_G(A)\cong\GF(q^e)$.

\begin{edited}
Throughout, \cedit{$K$ denotes the stabiliser in $\GL(V)$ of the current $\cS(V)$, that is,
the subgroup of $\GL(V)$ that preserves each element of $\cS(V)$}; so $G\le K$, and $K$ decreases as $\cS(V)$ grows.
If $A\cong B$ as $G$-modules, then we choose one solution $(\lambda,\mu)$ of
$\lambda(\alpha_{ij})\mu^\tr=0$ with $\lambda\ne0\ne\mu$, and add to $\cS(V)$ two distinct
$(\lambda,\mu)$-modules $U_1$ and $U_2$. If there is no such solution, then, by
Lemmas~\ref{3.3} and~\ref{split}, $\cS(V)$ is already dense.
The proof of Lemma~\ref{homKG} shows that $U_1$ and $U_2$ force $A$ and $B$ to be
isomorphic as $K$-modules; since $U_1$ and $U_2$ remain in $\cS(V)$, this holds for every
later value of $K$. It would suffice to add $U_1$ and $U_2$ only if $A$ and $B$ are not
already isomorphic as $K$-modules; adding them unconditionally costs at most two
elements of $\cS(V)$, and avoids a test for $K$-isomorphism.

If $K=G$, then $\cS(V)$ is already dense, $K$ is the closure of $G$, and the
procedure terminates without computing $\Ext_K(A,B)$.
\end{edited}

Now assume that $K>G$.
We look for $G$-submodules $U$ of $V$
that are not $K$-submodules, and such that $(U+\J(V))/\J(V)$ is
irreducible and $U\cap\J(V)$ is a maximal submodule of $\J(V)$.

To this end, \edit{apply the construction of $(\alpha_{ij})$ to $V$ as a $K$-module, to}
obtain an $m\times n$ array $(\beta_{ij})$ of elements of
$\Ext_K(A,B)$. The inclusion of $G$ into $K$ induces the restriction
map from $\Ext_K(A,B)$ to $\Ext_G(A,B)$, taking $\beta_{ij}$ to
$\alpha_{ij}$.
The array $(\beta_{ij})$ is computed from the same data as $(\alpha_{ij})$: the same
modules $A$, $A_i$, $B$ and $B_j$, and the same isomorphisms $\varphi_i\colon A\to A_i$ and
$\psi_j\colon B\to B_j$; we may take $A=A_1$ and $B=B_1$, with $\varphi_1$ and $\psi_1$ the
identity. This makes sense, since $K$ preserves every $G$-submodule of $V/\J(V)$ and of
$\J(V)$, so Lemma~\ref{sections} shows that the $\varphi_i$ and $\psi_j$ are
$K$-isomorphisms, and every $G$-endomorphism of $A$ or of $B$ is a $K$-endomorphism.
Since $G\le K$, it follows that $\End_K(A)=\End_G(A)=F_1$ and $\End_K(B)=\End_G(B)=F_2$.
So $\Ext_K(A,B)$ is also an $F_1\otimes_{\GF(q)}F_2$-module, and the restriction map from
$\Ext_K(A,B)$ to $\Ext_G(A,B)$ is $F_1\otimes_{\GF(q)}F_2$-linear.

\begin{lemma}\label{homKG}$\Hom_K(A,B)=\Hom_G(A,B)$.
\end{lemma}

\begin{proof}\editcolor
Since $G\le K$, $\Hom_K(A,B)\le\Hom_G(A,B)$, and $\Hom_G(A,B)=0$ if $A\not\cong B$ as
$G$-modules. Otherwise, write $\overline{X}=X/[\mu]^\perp$ for $[\mu]^\perp\le X\le V$, where
$(\lambda,\mu)$ is the solution chosen above. The $G$-complements to $\overline{\J(V)}\cong B$
in $\overline{W_\lambda}$ form a single orbit under $\Hom_G(A,B)$, acting regularly, and the
$K$-complements, if any, form a single orbit under $\Hom_K(A,B)$. Since $\overline{U_1}$ and
$\overline{U_2}$ are distinct $K$-complements, $\Hom_K(A,B)\ne0$, so $A\cong B$ as
$K$-modules. Hence $|\Hom_K(A,B)|=|\End_K(A)|=|\End_G(A)|=|\Hom_G(A,B)|$, and so
$\Hom_K(A,B)=\Hom_G(A,B)$.
\end{proof}

\begin{lemma}\label{extcrit}Let $\lambda\in F_1^m$ and $\mu\in F_2^n$ be non-zero, with $\lambda(\alpha_{ij})\mu^\tr=0$.
\edit{Every} $(\lambda,\mu)$-module is $K$-invariant if $\lambda(\beta_{ij})\mu^\tr=0$, and none
is $K$-invariant otherwise.
In particular, every $G$-submodule $U$ of $V$ such that $(U+\J(V))/\J(V)$ is irreducible and
$U\cap\J(V)$ is a maximal submodule of $\J(V)$ is $K$-invariant if and only if
$\lambda(\beta_{ij})\mu^\tr=0$ for all $\lambda$ and $\mu$ with $\lambda(\alpha_{ij})\mu^\tr=0$.
\end{lemma}

\begin{proof}As in Lemma~\ref{split}, the class of $W_\lambda/[\mu]^\perp$ as a $K$-module is
$\lambda(\beta_{ij})\mu^\tr$, and a $(\lambda,\mu)$-module is $K$-invariant if and only if
the corresponding complement is a $K$-complement. If $\lambda(\beta_{ij})\mu^\tr\ne0$, then
there is no $K$-complement, so no $(\lambda,\mu)$-module is $K$-invariant. If
$\lambda(\beta_{ij})\mu^\tr=0$, then there is a $K$-complement. The $G$-complements form a
single orbit under $\Hom_G(A,B)$, and the $K$-complements a single orbit under
$\Hom_K(A,B)$; these groups are equal by Lemma~\ref{homKG}, so every $G$-complement is a
$K$-complement, and every $(\lambda,\mu)$-module is $K$-invariant.
The final assertion follows, since every such $U$ is a $(\lambda,\mu)$-module for some
$\lambda$ and $\mu$.
\end{proof}

Note that these are vector equations and inequations, so if $d_G$ and
$d_K$ are the dimensions over $\GF(q)$ of 
$\Ext_G(A,B)$ and $\Ext_K(A,B)$ respectively,
then  there are $d_G$
simultaneous scalar equations that must all be satisfied and $d_K$
equations in the same variables of which at least one must fail to be
satisfied.  These (in-)equations are tackled as follows.

We write each $\lambda_i\in F_1$ and each $\mu_j\in F_2$ in coordinates with
respect to $\GF(q)$-bases of $F_1$ and $F_2$; note that $F_1\otimes_{\GF(q)}F_2$ need not
be a field, but its action on $\Ext_G(A,B)$ is $\GF(q)$-linear. So each coordinate of
$\lambda(\alpha_{ij})\mu^\tr$ with respect to a $\GF(q)$-basis of $\Ext_G(A,B)$ is a
bilinear polynomial over $\GF(q)$ in the $me_1+ne_2$ coordinates of $\lambda$ and $\mu$.
Let ${\mathcal I}_G$ be the ideal generated by these polynomials, let ${\mathcal I}_K$
be the ideal obtained in the same way from $(\beta_{ij})$ and $\Ext_K(A,B)$, and let
$V_G$ and $V_K$ be their sets of zeros in $\GF(q)^{me_1+ne_2}$. 
Since restriction
takes $\beta_{ij}$ to $\alpha_{ij}$, we deduce that $V_K\subseteq V_G$, so by
Lemmas~\ref{3.3} and~\ref{extcrit}, $K$ is the closure of $G$ if 
and only if $|V_G|=|V_K|$. Thus the
test is a comparison of numbers of $\GF(q)$-rational points\edit{: we need not decide
whether ${\mathcal I}_G$ and ${\mathcal I}_K$ have the same radical, which would require
Gr\"obner basis computations that are much too slow in practice}. The points of $V_G$ may be normalised as described below, and the
comparison is then between the numbers of normalised points.

\edit{Suppose that $|V_K|<|V_G|$, so $K$ is not the closure of $G$. Lemma~\ref{completion}
shows that adding one $(\lambda,\mu)$-module for each point of $V_G\setminus V_K$ completes
$\cS(V)$.}

\begin{lemma}\label{completion}With the above notation, let $K'$ be the
subgroup of $K$ that also preserves, 
for each point $(\lambda,\mu)$ of $V_G\setminus V_K$,
one $(\lambda,\mu)$-module. 
Then $V_{K'}=V_G$, and $K'$ is the closure of $G$.
\end{lemma}

\begin{proof}Define $\beta'_{ij}$ and $V_{K'}$ for $K'$ as $\beta_{ij}$ and $V_K$ were defined for $K$.
Since $K'\le K$, restriction from $K$ to $K'$ takes $\beta_{ij}$ to $\beta'_{ij}$, so
$V_K\subseteq V_{K'}$. If $(\lambda,\mu)\in V_G\setminus V_K$, then the \edit{chosen}
$(\lambda,\mu)$-module $U$\edit{, which exists by Lemma~\ref{split},} is $K'$-invariant, so $U/[\mu]^\perp$ is a $K'$-complement to
$\J(V)/[\mu]^\perp$ in $W_\lambda/[\mu]^\perp$; hence this extension splits as a $K'$-module, and
$(\lambda,\mu)\in V_{K'}$. So $V_G\subseteq V_{K'}\subseteq V_G$. Finally,
$\Hom_K(A,B)\le\Hom_{K'}(A,B)\le\Hom_G(A,B)$, so $\Hom_{K'}(A,B)=\Hom_G(A,B)$ by
Lemma~\ref{homKG}, and $K'$ is the closure of $G$ by Lemmas~\ref{3.3} and~\ref{extcrit},
applied with $K'$ in place of $K$.
\end{proof}

\begin{edited}
To process a point
$(\lambda,\mu)$ of $V_G$, we add one $(\lambda,\mu)$-module to $\cS(V)$. By
Lemma~\ref{split}, it is unique if $A\not\cong B$; if $A\cong B$, then there are $q^e$ of
them, but by Lemma~\ref{extcrit} either all are $K$-invariant or none is. Processing every
point of $V_G$ gives a dense set, but $V_G$ may be large, and computing $\Ext_K(A,B)$ is
expensive when $K$ is large. \nedit{Section~\ref{homalg} describes how we reduce both costs.}
\end{edited}

To facilitate the calculation, the
condition that the first non-zero values of $\lambda_i$ and $\mu_j$
should be 1 is enforced.   So we compute,
for all integers $x$ and $y$ with $1\le x \le m$ and $1\le y \le n$, the solutions of
the equations
with $\lambda_i=0$ for $i<x$, and $\lambda_x=1$, and $\mu_j=0$ for $j<y$, and $\mu_y=1$.
From now on, $V_G$ and $V_K$ denote the sets of these normalised solutions. Each pair
$([\lambda],[\mu])$ with $\lambda\ne0\ne\mu$ is represented exactly once, and since the
equations are bilinear, $|V_G|=|V_K|$ for the normalised sets if and only if it holds
for the original ones.

The normalised solutions are found by linear algebra: for a fixed normalised $\mu$ the equations are linear in $\lambda$; their
solutions form a subspace of $\GF(q)^{me_1}$, and for each $x$ the normalised solutions
$\lambda$ with $\lambda_i=0$ for $i<x$ and $\lambda_x=1$ form an affine subspace of
it. The same holds with the roles of $\lambda$ and $\mu$ interchanged. So $V_G$ is
found by solving $\min(N_1,N_2)$ systems of linear equations, where \edit{$N_1$ and $N_2$
are the numbers of normalised $\lambda$ and $\mu$ respectively. These are the numbers of
points of the projective spaces of dimensions $m-1$ over $F_1$ and $n-1$ over $F_2$.
The same applies to
$V_K$.}

\begin{redited}
Not every point of $V_G$ need be processed. For a point $p=(\lambda,\mu)$, written in
coordinates as above, let $o(p)=\lambda^\tr\mu$, an $me_1\times ne_2$ matrix over $\GF(q)$,
and for a set $P$ of points let $O(P)$ be the span of the $o(p)$ for $p\in P$.
Each generator of ${\mathcal I}_G$ is bilinear in $\lambda$ and $\mu$, so its value at $p$ is
$\langle C,o(p)\rangle$ for some matrix $C$, where $\langle\ ,\ \rangle$ is the standard inner
product on matrices. Let $C_G$ and $C_K$ be the spaces spanned by these matrices for
${\mathcal I}_G$ and ${\mathcal I}_K$. So $p\in V_G$ if and only if $o(p)\in C_G^\perp$, and
similarly for $V_K$. In particular, $O(V_G)\le C_G^\perp$, so
$\dim O(V_G)\le me_1ne_2-\dim C_G$.
\end{redited}

\begin{lemma}\label{span}\rcolor
Let $P\subseteq V_K$ with $O(P)=O(V_G)$. Then $V_K=V_G$, and $K$ is the closure of $G$.
\end{lemma}

\begin{proof}\rcolor
Since $C_K$ is orthogonal to $O(P)=O(V_G)$, every point of $V_G$ lies in $V_K$, and $K$ is
the closure of $G$ by Lemmas~\ref{3.3} and~\ref{extcrit}.
\end{proof}

\begin{redited}
By Lemma~\ref{extcrit}, if one $(\lambda,\mu)$-module for a point $p=(\lambda,\mu)$ of $V_G$
has been added to $\cS(V)$, then $p\in V_K$. So if $P$ is a set of such points and
$\dim O(P)=me_1ne_2-\dim C_G$, then $O(P)=O(V_G)$, and Lemma~\ref{span} applies. This test does not
require $O(V_G)$, whose computation requires listing $V_G$.
\end{redited}

\subsection{The algorithm for the homogeneous case}\label{homalg}\hfill

\begin{redited}
We summarise the construction of $\cS(V)$ when $V/\J(V)$ and $\J(V)$ are homogeneous and
reducible, as in Section~\ref{homogeneous}; Section~\ref{gencase} reduces the general case
to this one. By Lemma~\ref{span}, it suffices to find points of $V_K$ whose $o(p)$ span $O(V_G)$.
Steps~\ref{h2} and~\ref{h3} of the algorithm try to do this cheaply; if they fail, then
Step~\ref{h4} attempts to verify directly that $V_K=V_G$, and Step~\ref{h5} completes the construction.

We say that $V_G$ is \emph{listed} if the $\min(N_1,N_2)$ systems of linear equations of
Section~\ref{homogeneous} have been solved, so $V_G$ is known as a union of affine
subspaces; this is practical only if $\min(N_1,N_2)$ is not too large.
The positive integers $M$, $N$ and $c$ are parameters; see Section~\ref{implement}.
Throughout, $P$ denotes the set of points processed so far: to \emph{process}
a point $p$, we add
a $(\lambda,\mu)$-module for $p$ to $\cS(V)$ and add $p$ to $P$. If $A\cong B$, then
processing the first point adds the two modules $U_1$ and $U_2$ of Section~\ref{homogeneous},
rather than one. After Step~\ref{h1}, the set $\cS(V)$ changes only when a point is processed,
or if modules are removed at the end of Step~\ref{h3}. \cedit{Whether a point is
processed depends only on $o(p)$, on $P$ and, in Step~\ref{h5}, on $V_{K_0}$; in particular, we do not test whether its
$(\lambda,\mu)$-modules are $K$-invariant, so a processed point need not reduce $K$.} As in
Section~\ref{homogeneous}, \cedit{$K$ denotes the stabiliser in $\GL(V)$ of the current $\cS(V)$}; so $P\subseteq V_K$. The algorithm computes $K$ only in Step~\ref{h3}.
\begin{enumerate}
\item\label{h1} Initialise $\cS(V)$ to $\cS(\J(V))\cup\pi^{-1}({\mathcal T})$. Compute $\Ext_G(A,B)$, the
$\alpha_{ij}$ and $C_G$, and list $V_G$ if $\min(N_1,N_2)$ is not too large (see
Section~\ref{implement}).
\item\label{h2} If $V_G$ is listed and $\dim O(V_G)\le M$, then run through the points of
$V_G$, processing a point $p$ only if $o(p)\notin O(P)$, and return $\cS(V)$ (see
Lemma~\ref{span}).
\item\label{h3} \cedit{Repeat the following until it stops.
\begin{itemize}
\item Choose at random at most $N$ points of $V_G$ that lie in no earlier sample, and process
each point $p$ of this sample with $o(p)\notin O(P)$.
\item If $V_G$ is listed and every point of $V_G$ has now been sampled, or $\dim O(P)=me_1ne_2-\dim C_G$, then
return $\cS(V)$ (see Lemma~\ref{span}).
\item If a point of the sample was processed, or $K$ has not yet been computed, then compute $K$; if $K=G$, then return $\cS(V)$.
\item If $K$ is unchanged by $c$ successive samples, then remove the points of these $c$ samples from $P$ and their modules from $\cS(V)$, and stop.
\end{itemize}
Observe that this loop stops after finitely many samples: each sample either leaves $K$ unchanged or
replaces it by a proper subgroup; since $K$ is finite, it changes only finitely often.}
\item\label{h4} Compute $\Ext_K(A,B)$, the $\beta_{ij}$ and $C_K$. If $C_K=C_G$, then
return $\cS(V)$ (see Lemmas~\ref{3.3} and~\ref{extcrit}).
\item\label{h5} Let $K_0$ be the current value of $K$. \cedit{
\begin{itemize}
\item List $V_G$, if it is not already listed, and $V_{K_0}$.
\item Run through the points of $V_G\setminus V_{K_0}$, processing a point $p$ only if
$o(p)\notin O(V_{K_0}\cup P)$, and stopping as soon as $\dim O(V_{K_0}\cup P)=me_1ne_2-\dim C_G$.
\item Return $\cS(V)$ (see below).
\end{itemize}
Observe that each point processed in this step is added to $P$, so $O(V_{K_0}\cup P)$ grows as the step
proceeds, although $V_{K_0}$ is fixed.}
\end{enumerate}

If $o(p)\in O(P)$, then $p\in V_K$, since $P\subseteq V_K$ and $C_K$ is orthogonal to
$O(P)$. So a point that is not processed in Step~\ref{h3} has $K$-invariant
$(\lambda,\mu)$-modules, and if no point of a sample is processed, then $K$ is unchanged and
is not recomputed. Also, $K$ is computed in the first pass
through the loop of Step~\ref{h3}, unless the algorithm has already returned $\cS(V)$. The modules removed at the end of Step~\ref{h3} \cedit{were added for points of samples that did not
change $K$, so removing them} leaves $K$ unchanged for Step~\ref{h4}.

Only Step~\ref{h4} computes $\Ext_K(A,B)$, so it is computed at most once. \cedit{The exit $K=G$ in Step~\ref{h3} is sufficient for density, but not
necessary: if $\cS(V)$ is dense, then $K$ is the closure of $G$, which may be larger than $G$.
So the exits that use $O(P)$ or $\Ext_K(A,B)$ are needed.}
Steps~\ref{h2} and~\ref{h3} are not needed for correctness, provided that $K$ is computed before Step~\ref{h4}. They reduce the number of points
processed and often avoid computing $K$ or $\Ext_K(A,B)$; also Step~\ref{h3} does not
require $V_G$ to be listed.

\cedit{Let $K_1$ be the stabiliser in $\GL(V)$ of the set returned in
Step~\ref{h5}. Since $K_1\le K_0$, we deduce that $V_{K_0}\subseteq V_{K_1}$, as
in the proof of Lemma~\ref{completion}; also $P\subseteq V_{K_1}$. If Step~\ref{h5} stops early, then
$O(V_{K_0}\cup P)=O(V_G)$, since $O(V_{K_0}\cup P)\le O(V_G)\le C_G^\perp$ and $\dim O(V_{K_0}\cup P)=me_1ne_2-\dim C_G=\dim C_G^\perp$.
Otherwise, every point
of $V_G\setminus V_{K_0}$ either lies in $P$ or satisfies $o(p)\in O(V_{K_0}\cup P)$, so again
$O(V_{K_0}\cup P)=O(V_G)$. Hence $K_1$ is the closure of $G$, by Lemma~\ref{span} applied to $K_1$ and
$V_{K_0}\cup P$.}

In general, the set $\cS(V)$ returned by the algorithm is redundant.
\end{redited}

\subsection{The general case}\label{gencase} \hfill

The assumption that  $V/\J(V)$ and $\J(V)$ are homogeneous is now
dropped. We write $V/\J(V)=\oplus_{i=1}^sH_i$ and
$\J(V)=\oplus_{j=1}^t L_j$ for the decompositions of $V/\J(V)$ and
$\J(V)$ into the direct sums of their homogeneous components.

\subsubsection{$\J(V)$ is homogeneous}\hfill

\edit{Let} $t=1$, and let the irreducible submodules of $\J(V)$ be isomorphic to $B$.
For $1\le i\le s$ let the irreducible submodules of $H_i$ be isomorphic to $A_i$, and
let $W_i$ be the inverse image of $H_i$ under the projection $\pi$ of $V$ onto
$V/\J(V)$.
By the Krull--Schmidt theorem, $W_i=T_i\oplus S_i$ where $T_i$ is a direct sum of
reducible indecomposable modules and $S_i$ is semi-simple. The modules $T_i$ and $S_i$
are determined up to isomorphism, but not in general as submodules of $W_i$; we fix such
a decomposition for each $i$.

\begin{lemma}\label{Ti}With the above notation,
\begin{enumerate}[(i)]\item $T_i\cap\J(V)=\J(T_i)$, so $T_i/\J(T_i)$ is isomorphic to a submodule of $H_i$;
in particular, $T_i/\J(T_i)$ and $\J(T_i)$ are homogeneous;
\item if $A_i\not\cong B$, then $S_i\cap\J(V)$ is the 
sum of the submodules of $S_i$ that are isomorphic to $B$.
\end{enumerate}
\end{lemma}

\begin{proof}(i) Let $X$ be a reducible indecomposable direct summand of $T_i$. Then
$\Soc(X)=\J(X)$, since a simple submodule $S$ of $X$ not contained in $\J(X)$ would
satisfy $X=S\oplus M$ for a maximal submodule $M$ of $X$ that contains $\J(X)$ but not $S$.
So $\Soc(T_i)=\J(T_i)$. Now $T_i\cap\J(V)$ is semi-simple, so
$T_i\cap\J(V)\le\Soc(T_i)=\J(T_i)\le T_i\cap\J(V)$. Hence $T_i/\J(T_i)\cong
(T_i+\J(V))/\J(V)\le H_i$.

(ii) The image under $\pi$ of a submodule of $S_i$ isomorphic to $B$ is either zero or
isomorphic to $B$; since it lies in $H_i$ and $A_i\not\cong B$, it is zero. Conversely,
$S_i\cap\J(V)$ is a submodule of $\J(V)$\edit{, and so} is a sum of copies of $B$.
\end{proof}

By Lemma~\ref{Ti}(i), a dense set of submodules of $T_i$ can be constructed as in the
previous subsections. If $A_i\cong B$\edit{, which holds for at most one value of $i$,} then $\J(W_i)=\J(T_i)$ and
$W_i/\J(W_i)\cong T_i/\J(T_i)\oplus S_i$, and both of these are homogeneous of the
same type; so the same \edit{construction} applies to $W_i$.
For each $i$ let $\cS_i$ be a dense set of submodules of $T_i$ if $A_i\not\cong B$,
and of $W_i$ if $A_i\cong B$. Let ${\mathcal T}_1$ be a dense set of submodules of
$\Soc(V)$, and let ${\mathcal T}_2$ be the set of inverse images under $\pi$ of the
elements of a dense set of submodules of $V/\J(V)$.

\begin{proposition}\label{T1prop}With the above notation, 
$\cS:=\bigcup_i\cS_i\cup{\mathcal T}_1\cup{\mathcal T}_2$ is
a dense set of $G$-submodules of $V$.
\end{proposition}

\begin{proof}Let $K$ be the intersection of the stabilisers in $\GL(V)$ of the elements of $\cS$,
and let $U$ be a $G$-submodule of $V$. We prove that $U$ is $K$-invariant.
We note the following.
\begin{enumerate}[(a)]\item Since ${\mathcal T}_1$ is dense in $\Soc(V)$, every $G$-submodule of $\Soc(V)$\edit{,
including $\Soc(V)$ itself by Remark~\ref{rem:dense},} is $K$-invariant; in
particular, so are $\J(V)$, its $G$-submodules, and $S_i$ for every $i$.
\item Hence $K$ acts on $V/\J(V)$, and since $\cS$ contains ${\mathcal T}_2$, every
$G$-submodule of $V/\J(V)$ is $K$-invariant; in particular, so is $W_i$ for every $i$.
\item If $A_i\not\cong B$, then \edit{$\cS_i$ is dense in $T_i$, so $T_i$ is $K$-invariant by
Remark~\ref{rem:dense}, and so are all of its $G$-submodules.} If $A_i\cong B$, then all $G$-submodules of $W_i$ are $K$-invariant.
\end{enumerate}
Now $\pi(U)=\bigoplus_i(\pi(U)\cap H_i)$, and $\pi(U\cap W_i)=\pi(U)\cap H_i$. So
$\sum_i(U\cap W_i)$ contains $U\cap\J(V)$ and maps onto $\pi(U)$, and hence is equal to
$U$. So we may assume that $U\le W_i$ for some $i$, which we now fix.
If $A_i\cong B$, then $U$ is $K$-invariant by~(c). So suppose that $A_i\not\cong B$.

Let $\rho_T$ and $\rho_S$ be the projections of $W_i=T_i\oplus S_i$ onto $T_i$ and $S_i$. These
are $K$-homomorphisms, since $W_i$, $T_i$ and $S_i$ are $K$-invariant. Let
$U_T=\rho_T(U)$, $N_T=U\cap T_i$, $U_S=\rho_S(U)$ and $N_S=U\cap S_i$; these are $G$-submodules
of $T_i$ or of $S_i$, so \edit{they} are $K$-invariant by~(a) and~(c). By Goursat's lemma, 
there is a
$G$-isomorphism $\theta$ from $U_T/N_T$ to $U_S/N_S$ such that
\[
U=\{x+y : x\in U_T,\ y\in U_S,\ \theta(x+N_T)=y+N_S\},
\]
so it suffices to prove that $\theta$ is a $K$-homomorphism.

Write $J=\J(V)$. The module $U_S/N_S$ is semi-simple, and hence so is $U_T/N_T$.
By Lemma~\ref{Ti}(i), the image $(U_T\cap J+N_T)/N_T$ of $U_T\cap J$ in $U_T/N_T$ is
a sum of copies of $B$, and the corresponding quotient $U_T/(U_T\cap J+N_T)$ is
isomorphic to a section of $H_i$, so \edit{it} is a sum of copies of $A_i$. So
$(U_T\cap J+N_T)/N_T$ is the homogeneous component of $U_T/N_T$ of type $B$, and
similarly, by Lemma~\ref{Ti}(ii), $(U_S\cap J+N_S)/N_S$ is the homogeneous component
of $U_S/N_S$ of type $B$. Since $\theta$ preserves homogeneous components, it induces
$G$-isomorphisms
\begin{align*}
\theta_B &: (U_T\cap J+N_T)/N_T\to(U_S\cap J+N_S)/N_S \quad\mbox{and}\\
\theta_A &: U_T/(U_T\cap J+N_T)\to U_S/(U_S\cap J+N_S),
\end{align*}
and it suffices to prove that these are $K$-homomorphisms.
The natural isomorphisms
\begin{align*}
(U_T\cap J+N_T)/N_T&\cong(U_T\cap J)/(N_T\cap J) \quad\mbox{and}\\
(U_S\cap J+N_S)/N_S&\cong(U_S\cap J)/(N_S\cap J)
\end{align*}
are $K$-isomorphisms onto sections of $J$. By~(a) and Lemma~\ref{sections}
applied to $J$, $\theta_B$ is a $K$-homomorphism\edit{, unless $J$ is irreducible and $B$ is not
absolutely irreducible}. Similarly, $\pi$ induces $K$-isomorphisms
\begin{align*}
U_T/(U_T\cap J+N_T)&\cong(U_T+J)/(N_T+J) \quad\mbox{and}\\
U_S/(U_S\cap J+N_S)&\cong(U_S+J)/(N_S+J)
\end{align*}
onto sections of $H_i$. By~(b) and Lemma~\ref{sections} applied to $H_i$,
$\theta_A$ is a $K$-homomorphism\edit{, unless $H_i$ is irreducible and $A_i$ is not absolutely
irreducible}.

\editcolor In the two exceptional cases, the map in question is zero. We may assume that
$T_i\ne0$; otherwise, $U\le S_i\le\Soc(V)$ is $K$-invariant by~(a). So $\J(T_i)\ne0$.
If $J$ is irreducible, then $\J(T_i)=J$, so $S_i\cap J=0$, the codomain of $\theta_B$ is
zero, and so $\theta_B=0$. If $H_i$ is irreducible, then $(T_i+J)/J\cong T_i/\J(T_i)$ is
non-zero, so equals $H_i$, and $\dim J=\dim W_i-\dim H_i=\dim\J(T_i)+\dim S_i$. Since
$\J(T_i)\le J\le\Soc(W_i)=\J(T_i)\oplus S_i$, it follows that $J=\J(T_i)\oplus(J\cap S_i)$; so
$\dim(J\cap S_i)=\dim S_i$, and $S_i\le J$. Hence $U_S\le J$, the codomain of $\theta_A$ is
zero, and so $\theta_A=0$.
\end{proof}

We comment on two features of this construction.
First, ${\mathcal T}_1$ must be dense in $\Soc(V)$, not merely in $\J(V)$. Let
$V=X\oplus X\oplus A'$, where $X$ is indecomposable with $X/\J(X)\cong A\not\cong B$
and $A'\cong A$. An element of $\GL(V)$ that fixes $X\oplus X$ pointwise and maps $a'$ to
$a'+f(a')$, for a non-zero linear map $f:A'\to\J(V)$, preserves every element of
$\bigcup_i\cS_i$, of a dense set of submodules of $\J(V)$, and of ${\mathcal T}_2$,
but does not preserve $A'$.
Secondly, if $A_i\cong B$, then $\cS_i$ must be dense in $W_i$, not merely in $T_i$.
Let $V=X\oplus Y$, where $X$ and $Y$ are indecomposable, $X/\J(X)\cong A\cong B$,
$Y/\J(Y)\cong A'\not\cong A$, and $\J(X)$ and $\J(Y)$ are sums of copies of $B$. Let
$f$ be a non-zero $G$-homomorphism from $X$ to $\J(Y)$ with kernel $\J(X)$. Then
$W_1=X\oplus\J(Y)$, and $U=\{x+f(x):x\in X\}$ is a $G$-submodule of $W_1$. If
$T_1=X$, then an element of $\GL(V)$ that fixes $\J(V)$ and $Y$ pointwise, preserves
$X$, and acts non-trivially on $X/\J(X)$ preserves every element of $\cS_1$, $\cS_2$,
${\mathcal T}_1$ and ${\mathcal T}_2$, but need not preserve $U$.

\subsubsection{$\J(V)$ is not homogeneous}\hfill

Now let $t>1$. For $1\le j\le t$ let $M_j=\bigoplus_{k\ne j} L_k$,
and let $V_j=V/M_j$.  Construct recursively a dense set ${\mathcal T}_j$ of
submodules of $V_j$, and let $\cS_j$ be
the set of inverse images of ${\mathcal T}_j$  under
the projection of $V$ onto $V_j$.  The recursion is founded on the
case when $\J(V_j)$ is homogeneous.
\begin{lemma}
With the above notation, and ${\mathcal T}_0$ a 
dense set of submodules of $\J(V)$,
$\cS := {\mathcal T}_0\cup\edit{(\cup_j\cS_j)}$ is 
a dense set of submodules of $V$.
\end{lemma}

\begin{proof}Let $K$ be the subgroup of $\GL(V)$ that preserves every element of $\cS$, and let $U$ be a
$G$-submodule of $V$. We prove that $K$ preserves $U$.
Since $\cS$ contains ${\mathcal T}_0$, every $G$-submodule of $\J(V)$, and in particular
every $M_j$, is $K$-invariant\edit{, by Remark~\ref{rem:dense}}; so $K$ acts on each $V_j$. Since $K$ preserves every element of
$\cS_j$, its action on $V_j$ preserves every element of ${\mathcal T}_j$, and hence, since
${\mathcal T}_j$ is dense in $V_j$, every $G$-submodule of $V_j$. So every $G$-submodule of
$V$ that contains $M_j$ for some $j$ is $K$-invariant. In particular, every $G$-submodule
of $V$ that contains $\J(V)$ is $K$-invariant, and by Lemma~\ref{3.3} we may assume that
$U\cap\J(V)$ is a maximal submodule of $\J(V)$. Then $\J(V)/(U\cap\J(V))$ is irreducible \edit{and} of
the same type as the irreducible submodules of $L_j$ for some $j$. For $k\ne j$, the image of
$L_k$ in $\J(V)/(U\cap\J(V))$ is zero, so $L_k\le U\cap\J(V)$. Hence $M_j\le U$, \edit{so} $U$ is
$K$-invariant.
\end{proof}

The set ${\mathcal T}_0$ cannot be omitted. \edit{For example, let $A$ and $A'$ be non-isomorphic irreducible $G$-modules. Let $W_1$
and $W_2$ be $G$-modules with $W_1/\J(W_1)\cong W_2/\J(W_2)\cong A\oplus A'$, whose socles
$B_1$ and $B_2$ are irreducible and non-isomorphic. Let $V$ be the fibre product of $W_1$
and $W_2$ over $A\oplus A'$.} Then $\J(V)=B_1\oplus B_2$, $V/B_2\cong W_1$ and $V/B_1\cong W_2$,
and every element of $\cS_1\cup\cS_2$ contains $\J(V)$; so every element of $\GL(V)$
that fixes a complement of $\J(V)$ pointwise preserves $\cS_1\cup\cS_2$, but such an element
need not preserve $B_1$.

\section{$V$ has Loewy length at least 3}\label{general}

In outline, the algorithm \DSub
for the general case could not be simpler.  
A set $\cS$ of submodules of $V$ is built up, and the intersection 
$K$ of the stabilisers
in $\GL(V)$ of the elements of $\cS$ is maintained.
First, a dense set of submodules of $\J(V)$ is constructed recursively and fed
into $\cS$. Then, for each irreducible submodule $A$ of $V/\J(V)$, a dense set of
submodules of the inverse image of $A$ under the projection of $V$ onto $V/\J(V)$ is
constructed recursively and fed into $\cS$. 
The recursion is founded on the case of
Loewy length at most 2. If $V/\J(V)$ is irreducible, then the inverse image of $A$ is
$V$, and instead $V$ is added to $\cS$.

There are two objections to this algorithm:  $V/\J(V)$ may have many 
irreducible submodules if it has repeated composition factors, and there
will be duplication arising from the recursive calls.  
The first of these difficulties we do not attempt to evade, but 
steps are taken to avoid duplication.

\begin{algorithm}[htb]
\DontPrintSemicolon
\caption{\protect\DSub{$V$}}\label{alg:process}
\ProcDef{\DSub{$V$}}{
  $\cS \leftarrow \emptyset$;\quad $K \leftarrow \GL(V)$;\quad $D \leftarrow \langle0\rangle$\;
  \Proc{$V$, {\tt false}}\;
  \KwRet{$\cS$, $K$}\;
}
\smallskip
\ProcDef{\Proc{$U$, {\tt flag}}}{
  \If{the Loewy length of $U$ is at most $2$}{
    \LTwo{$U$}\;
    \lIf{{\tt flag} is {\tt false}}{$D \leftarrow U$}
    \KwRet\;
  }
  \lIf{{\tt flag} is {\tt false}}{\Proc{$\J(U)$, {\tt false}}}
  \If{$U/\J(U)$ is irreducible}{
    \SAdjoin{$U$}\;
    \lIf{{\tt flag} is {\tt false}}{$D \leftarrow U$}
    \KwRet\;
  }
  \ForEach{irreducible $G$-submodule $A$ of $U/\J(U)$ that is not 
contained in $(U\cap D)/\J(U)$}{
    $X \leftarrow$ the inverse image of $A$ under the projection 
of $U$ onto $U/\J(U)$\;
    \Proc{$X$, {\tt true}}\;
  }
  \lIf{{\tt flag} is {\tt false}}{$D \leftarrow U$}
}
\end{algorithm}

The algorithm \DSub maintains three global variables:
$\cS$ and $K$ as above, and $D$, the largest term of the Jacobson 
series of $V$ all of
whose $G$-submodules are known to be $K$-invariant. It initialises these as
$\cS=\emptyset$, $K=\GL(V)$ and $D=\langle0\rangle$, and then calls the recursive
procedure $\Proc(U,\,{\tt flag})$ with $U=V$ and ${\tt flag}={\tt false}$; here $U$ is a
$G$-submodule of $V$ and {\tt flag} is a boolean. On return, $\cS$ is a dense set of
submodules of $V$, $K$ is the closure of $G$, and $D=V$; see Proposition~\ref{prop:process}.

In a call $\Proc(U,{\tt flag})$, the value of {\tt flag} is {\tt true} if it is known
that every $G$-submodule of $\J(U)$ is $K$-invariant, and it is otherwise {\tt false}.
When the call is completed, every $G$-submodule of $U$ is $K$-invariant, and $D$ is set
equal to $U$ if {\tt flag} is {\tt false}. Note that $D<U$ before this update of $D$.

The procedure \Proc\ calls two subsidiary procedures:  
\begin{itemize}
\item 
\SAdjoin{$U$}, 
where $U$ is a $G$-submodule of $V$,
does nothing if $U$ is $K$-invariant\edit{; otherwise,} it adds $U$ into $\cS$ and 
updates $K$ accordingly;  
\item  $\LTwo(U)$, where $U$
is a $G$-submodule of $V$ of Loewy length at most 2, constructs 
a dense set of submodules of $U$, as in Sections
\ref{semi-simple} and \ref{Loewylength2},
and applies \SAdjoin to each element of this set in turn.
\end{itemize}
The test in \SAdjoin\ serves only to keep $\cS$ small: adding a $G$-submodule
that is already $K$-invariant does not change $K$, so \DSub\ remains correct if
\SAdjoin\ adds $U$ unconditionally.

The condition on $A$ in the loop of \Proc\ is where duplication is avoided. 
It will be shown
that $\J(U)\le D$, so $(U\cap D)/\J(U)$ is a submodule of $U/\J(U)$; 
note that $D$ need
not be contained in $U$. Every $G$-submodule of $U\cap D$ is already 
$K$-invariant, so
no irreducible submodule $A$ of $(U\cap D)/\J(U)$ need be considered. 
In particular, if
a homogeneous component of $U/\J(U)$ lies in $(U\cap D)/\J(U)$, then none of its
irreducible submodules is considered.

 \begin{proposition}\label{prop:process}
 \DSub{$V$} returns a dense set $\cS$ of $G$-submodules of $V$, and the closure $K$ of $G$ in $\GL(V)$.
 \end{proposition}
 \begin{proof}
 The recursive procedure \Proc terminates.  The recursion is founded on the 
case of Loewy length at most 2, and the two recursive calls of \Proc take 
proper submodules of $U$
 as the first parameter.  This is clear for the first recursive call.  
The second recursive call is only made when $U/\J(U)$ is reducible, so 
 $X$ is a proper submodule of $U$.
 
Let $\ell$ be the Loewy length of $V$.
A call $\Proc(U, {\tt false})$ occurs only when $U$ is a term of the
Jacobson series of $V$.
So $\Proc(U, {\tt flag})$ is called precisely
 $\ell-1$ times with {\tt flag} = {\tt false}, $U$ taking successively 
the values $V,\J(V),\ldots,\J^{\ell-2}(V)$, these calls being completed
 in the opposite order, so that $D$ takes the successive values 
$\J^{\ell-2}(V),\J^{\ell-3}(V),\ldots, V$ as these calls
 are completed.
 
 Now consider a call to $\Proc (U, {\tt flag})$ with $U=W$ and 
{\tt flag} = {\tt true}.  
 We prove that $\J(W)\le D$.
 The above call arises from a recursive sequence of calls, with $U$
 taking successive values $W_0 = V > W_1 > \cdots  > W_k = W$, and corresponding flags ${\tt flag}_0,\ldots, {\tt flag}_k$,
where, for some $j$, ${\tt flag}_i = {\tt false}$ and $W_i=\J^i(V)$ for $i\le j$ and ${\tt flag}_i = {\tt true}$ for $i>j$.  
So a call to $\Proc(U,{\tt flag})$ with $U=\J^{j+1}(V)$ has been completed,
and $D$ has been set to $\J^{j+1}(V)$.  \edit{Hence} $W<\J^j(V)$, \edit{so} $\J(W) \le \J^{j+1}(V) = D$.
 
 We now prove that when a call to $\Proc(U, {\tt flag})$ is completed every $G$-submodule of $U$ is $K$-invariant.
 The inductive hypothesis is that every \edit{completed call to \Proc\ performed correctly}.  Namely, 
 if the first parameter is $W$, 
then every $G$-submodule of $W$ is $K$-invariant.
 
If $U$ has Loewy length at most 2, then this holds whatever the 
value of {\tt flag},
since \LTwo{$U$} constructs a dense set of submodules of $U$, as in
Sections~\ref{semi-simple} and \ref{Loewylength2}, 
and applies \SAdjoin\ to each of its elements\edit{; by Remark~\ref{rem:dense}, $U$ is then $K$-invariant}.

Assume $U$ has Loewy length at least 3.
 Suppose first that {\tt flag} is {\tt true}.  By the induction hypothesis, 
every $G$-submodule of $D$, and hence of $\J(U)$, is $K$-invariant.
 If $U/\J(U)$ is irreducible, then every $G$-submodule of $U$ is $K$-invariant with the possible exception of $U$ itself, which is added to $\cS$ with the consequent
 reduction of $K$ if $U$ is not already $K$-invariant.  
If $U/\J(U)$ is reducible, then let ${\mathcal A}$ be the set of irreducible 
$G$-submodules of $U/\J(U)$ that are not contained in $(U\cap D)/\J(U)$, and
 for all $A\in{\mathcal A}$ let $X_A$ be the inverse image of $A$ under the projection of $U$ onto $U/\J(U)$.
Every $G$-submodule $Y$ of $U$ is the sum of $Y\cap\J(U)$ and of submodules $Y_A$ with
$(Y_A+\J(U))/\J(U)=A$ irreducible. Now $Y\cap\J(U)\le D$. If $A\le(U\cap D)/\J(U)$, then
$Y_A\le U\cap D$; in both cases, these modules are $K$-invariant by the induction hypothesis.
Otherwise, $A\in{\mathcal A}$ and $Y_A\le X_A$. So it suffices to ensure that $K$ preserves every 
 $G$-submodule of $X_A$ for $A\in{\mathcal A}$.  This is enforced by the call $\Proc(X_A, {\tt true})$, which
 performs correctly by the induction hypothesis.  
 
 Now suppose that {\tt flag} is {\tt false}. Again, every $G$-submodule 
of $\J(U)$ is $K$-invariant since the earlier call to $\Proc(\J(U), {\tt false})$ has terminated correctly by the inductive hypothesis.
That call sets $D$ to $\J(U)$, so $U\cap D=\J(U)$. The rest of the call is the same as
when {\tt flag} is {\tt true}, and the argument above applies verbatim: here every
irreducible submodule of $U/\J(U)$ lies in ${\mathcal A}$. Finally, $D$ is set to $U$.
 \end{proof}

\section{Implementation and performance}\label{implement}
Our implementation in {\sc Magma} of these results is available at 
\cite{GITPAGE}.  Its principal function, {\tt DenseSubmodules}, implements
the algorithm of Section~\ref{general}: it constructs
a dense set of submodules of a $\GF(q)G$-module $V$ of arbitrary Loewy length
and, if required, the closure of $G$.

\begin{edited}
Let $E$ be the algebra of matrices that preserve every element of $\cS$; 
it is maintained
by solving linear equations. Its group of units is $K$, the stabiliser 
of $\cS$ in
$\GL(V)$. We construct $K$ using our existing implementations of the 
algorithms of \cite{BO, Sch}; this requires the Jacobson radical of $E$. 
Constructing $K$ can be expensive, so the test in \SAdjoin\ uses $E$ instead: 
since $K$ is the group of units of
$E$, an $E$-invariant subspace is $K$-invariant.
So the test in \SAdjoin\ does not require $K$; it is constructed only when 
needed in
Step~\ref{h3} of the algorithm of Section~\ref{homalg}, or once $\cS$ is
complete if the closure of $G$ is required.
Since maintaining $E$ requires solving
linear equations in up to $d^2$ unknowns, the test becomes expensive as 
$d$ grows; for large $d$ it is omitted, and every candidate is added to $\cS$.
This gives a larger dense set, at lower cost.
\end{edited}

We compute $V_G$ and $V_K$ by linear algebra, as described in
Section~\ref{homogeneous}; this is much faster in practice than 
\edit{constructing a
Gr\"obner basis of ${\cI}_G$ or ${\cI}_K$ and finding their points from it}.
We implemented the algorithm of Section~\ref{homalg} with $N=50$, $c=2$ and
$M=(c+1)N=150$. 
The choice of $M$ is heuristic: for $\dim O(V_G)\le M$, Step~\ref{h2} is
usually preferable to proceeding to the more expensive Step~\ref{h4}.
If $V_G$ is listed, then the sample size is the smaller of $N$
and $\lceil|V_G|/20\rceil$. The variety $V_G$ is listed only if the smaller projective space
of Section~\ref{homogeneous} has at most a supplied number of points. Otherwise, each point
in Step~\ref{h3} is found by choosing a random normalised $\mu$, solving the linear
equations for $\lambda$, and choosing a random normalised solution (or similarly with
$\lambda$ and $\mu$ interchanged); if Step~\ref{h5} is still needed, 
then the implementation reports failure.

We use extensively the standard machinery 
to construct extensions of modules developed by Derek Holt.  
He also provided additional functions to 
give access to the full functoriality of Ext, and to construct 
the cohomology class corresponding to a given extension. 
For details of these algorithms, see \cite[\S 7.6]{Handbook}.
The current {\sc Magma} implementation of {\tt Ext} requires a finite presentation on strong
generators for the input group\nedit{, $G$ or $K$}. If the largest basic orbit \nedit{of that
group} is ``large", then this may be prohibitively expensive to construct. 
\nedit{For $G$
there is no alternative, since $\Ext_G(A,B)$ defines $V_G$: 
if its largest basic orbit
exceeds a bound, then the implementation reports failure. 
If either $|K|$, which is known from
Step~\ref{h3}, or the length of the largest basic orbit of $K$ 
exceeds a bound, then we do not attempt to
construct a presentation of $K$. If none is available} and $V_G$ is listed, then we process the points of $V_G$ as in
Step~\ref{h2}; otherwise, the implementation reports failure. 

The algebra $E$ can also be used to
verify that $\cS$ is dense: if $E$ preserves
every $G$-submodule of $V$, then so does $K$. It suffices that $E$
preserves every $G$-submodule of $V$ that has a unique maximal submodule: a submodule
with two distinct maximal submodules is their sum, so, by induction on dimension, every
submodule is a sum of submodules that have a unique maximal submodule. If {\sc Magma}
can construct the lattice of submodules of $V$, then this check can be performed
directly, although it may cost much more than the construction of $\cS$. 
Otherwise, as a consistency check, one can choose random submodules of $V$, 
each generated by a few random elements, and check
that each is invariant under random elements of $E$.

\subsection{Some examples}
Using {\sc Magma} 2.29-10 on a laptop with an 
Intel Core Ultra 7 155U processor, we constructed Table~\ref{results}. 
The relevant inputs are available at \cite{GITPAGE}.
For each $\GF(q)G$-module $V$, we record its dimension $d$, its
Loewy length $\ell$, the number of its submodules, the size of the dense set $\cS$
constructed by {\tt DenseSubmodules}, and the CPU time $t$ in seconds to construct $\cS$.
\edit{Since our implementation is randomised, $|\cS|$ and $t$ may vary between runs.}
A count marked $\ge$ is a lower bound to the number of submodules of $V$; 
it is obtained as follows. If $X>Y$ are submodules of
$V$, then every submodule of $X/Y$ gives a submodule of $V$ between $Y$ and $X$.
As in Section~\ref{semi-simple}, the number of submodules of a semi-simple module is readily
computed: it is the product, over its homogeneous components $S^m$ with
$\End_G(S)\cong\GF(q^e)$, of $\sum_{k=0}^m\binom{m}{k}_{q^e}$. 
Applying this to the
layers of the radical series of $V$ shows that $V$ has at least
$$\sum_{i=0}^{\ell-1}\#\{\mbox{submodules of }\J^i(V)/\J^{i+1}(V)\}-(\ell-1)$$
submodules; we record the larger of this bound and the corresponding bound for 
the socle series. 

\begin{table}[htbp]
\centering
\small\setlength{\tabcolsep}{4pt}\renewcommand{\arraystretch}{1.3}
\begin{tabular}{|l|l|r|r|r|r|r|r|r|r|}
\hline
$G$ & $V$ & $q$ & $d$ & $\ell$ & \#submodules & $|\cS|$ & $t$ & $|\cS|$ & $t$ \\
 & & & & & & & & \multicolumn{2}{c|}{with test} \\
\hline
$\LL_2(11)$ & $S^{10}$, $\dim S=10$             & 7 & 100 & 1 & $1.9\cdot 10^{42}$     & \nedit{12} & \nedit{0.02} & -- & -- \\
\hline
$A_8$       & $\bigoplus_i P_i/\J^2(P_i)$        & 2 & 293 & 2 & $\ge 2.8\cdot 10^{8}$  & \nedit{124} & \nedit{0.62} & -- & -- \\
$3.A_6$     & $\bigoplus_i (P_i/\J^2(P_i))^{i+1}$ & 3 & 224 & 2 & $\ge 4.4\cdot 10^{37}$ & \nedit{386} & \nedit{4.99} & -- & -- \\
$\LL_3(4)$  & $\bigoplus_i P_i/\J^2(P_i)$        & 2 & 207 & 2 & $\ge 4.2\cdot 10^{6}$  & \nedit{75} & \nedit{0.26} & -- & -- \\
$\LL_2(16)$ & $\bigoplus_i P_i/\J^2(P_i)$        & 2 & 189 & 2 & $\ge 1.9\cdot 10^{7}$  & \nedit{92} & \nedit{0.30} & -- & -- \\
$\LL_2(16)$ & $(\J^2(P_1)/\J^4(P_1))^2$          & 2 & 168 & 2 & $\ge 1.5\cdot 10^{12}$ & \nedit{161} & \nedit{6.75} & -- & -- \\
$\LL_2(16)$ & $\J^2(P_1)/\J^4(P_1)$              & 4 & 84  & 2 & $\ge 1.2\cdot 10^{6}$  & \nedit{106} & \nedit{0.54} & -- & -- \\
\hline
$\LL_2(16)$ & $\J(P_4)/\J^6(P_4)$                & 2 & 148 & 5 & $\ge 8.3\cdot 10^{5}$  & \nedit{1582} & \nedit{5.83} & \nedit{69} & \nedit{356} \\
$\LL_2(16)$ & $\J^3(P_4)/\J^8(P_4)$              & 2 & 148 & 5 & $\ge 8.3\cdot 10^{5}$  & \nedit{2025} & \nedit{27.7} & \nedit{101} & \nedit{502} \\
\hline
$\LL_2(16)$ & $P_1$                              & 2 & 240 & 9 & $\ge 3.7\cdot 10^{5}$  & \nedit{1331} & \nedit{21.0} & \nedit{142} & \nedit{5480} \\
\hline
\end{tabular}
\medskip
\caption{Dense sets constructed by our implementation} \label{results}
\end{table}

Let $S_1,\dots,S_r$ be the irreducible $\GF(q)G$-modules 
\edit{up to isomorphism}, with projective covers
$P_1,\dots,P_r$. The module $P_i/\J^2(P_i)$ has Loewy length at most 2, and
$$\J(P_i/\J^2(P_i))\cong\bigoplus_{j=1}^r S_j^{\,\dim\Ext^1_G(S_i,S_j)}.$$
In the second to fifth rows of Table~\ref{results}, $V$ is built from the modules
$P_i/\J^2(P_i)$, whose dimensions are listed in Table~\ref{dims}: in the second, fourth and
fifth rows, $V=\bigoplus_{i=1}^r P_i/\J^2(P_i)$; in the third, $G=3.A_6\le\SL_3(4)$ and
$V=\bigoplus_{i=1}^4 (P_i/\J^2(P_i))^{i+1}$ over $\GF(3)$.

\begin{table}[htbp]
\centering
\small\renewcommand{\arraystretch}{1.3}
\begin{tabular}{|l|r|r|l|}
\hline
$G$ & $q$ & $r$ & dimensions of $P_1/\J^2(P_1),\ldots,P_r/\J^2(P_r)$ \\
\hline
$A_8$       & 2 & 8 & $61, 34, 34, 29, 21, 25, 25, 64$ \\
$3.A_6$     & 3 & 4 & $9, 12, 20, 18$ \\
$\LL_3(4)$  & 2 & 5 & $37, 27, 27, 52, 64$ \\
$\LL_2(16)$ & 2 & 6 & $9, 44, 16, 56, 16, 48$ \\
\hline
\end{tabular}
\medskip
\caption{The modules $P_i/\J^2(P_i)$ for the second to fifth rows of Table~\ref{results}} \label{dims}
\end{table}

In the remaining rows, $G=\LL_2(16)$, and $P_1$ and
$P_4$ are the projective covers over $\GF(2)$ of the trivial module and of a
16-dimensional irreducible module that is not projective; these have dimensions 240
and 256 and Loewy length 9. The module $\J^2(P_1)/\J^4(P_1)$ has dimension 84; we take
two copies of it over $\GF(2)$, and one copy over $\GF(4)$. The last row 
is $P_1$.

The variety $V_G$ of Section~\ref{homogeneous} may be large: in the sixth row of
Table~\ref{results}, it has $17825775$ points. Our implementation samples \edit{150}
points, and then finds that $V_K=V_G$, so no \edit{additional points} need be processed.
Similarly, if $G=C_2^4{:}C_5$ and $V$ is a 37-dimensional $\GF(16)G$-module of
Loewy length 2, then in three sections the smaller projective space has more than
$10^6$ points, so $V_G$ is not listed. Instead, 
our implementation samples \nedit{50 points of $V_G$ directly;
the matrices $o(p)$ for these points span a space of dimension 
$me_1ne_2-\dim C_G$, so $V_K=V_G$, and
$\Ext_K(A,B)$ is not computed; and we obtain a dense set of 
288 submodules in 0.7 seconds.}
In the third row, $V$ has six sections of the kind considered in
Section~\ref{homogeneous}. \nedit{Their varieties $V_G$ have 520, 16, 298480, 130, 54472600
and 4840 points, of which only 16, 6, 54, 13, 89 and 24 are processed;
neither $K$ nor $\Ext_K(A,B)$ is computed.}
By default, our implementation omits the test in \SAdjoin\ for large $d$.
For the last three rows, 
we also record $|\cS|$ and $t$ when the test is applied: $\cS$ is
smaller, but its construction is slower.

The procedure \Proc\ considers every irreducible submodule 
of $U/\J(U)$ that is not contained in $(U\cap D)/\J(U)$; there may be
exponentially many of these. Our implementation reports failure if 
their number
exceeds a limit, by default $10^4$. 
We applied {\tt DenseSubmodules} to the 144 pairwise
non-isomorphic indecomposable modules $\J^a(P)/\J^b(P)$ of dimension 
at most 150, where $P$
runs over the projective indecomposable modules for 
$\LL_2(16)$ over $\GF(p)$ for
$p=2,3,5$. In 143 cases, it constructed a dense set in 
less than 30 seconds. In the remaining case,
some $U/\J(U)$ has $69906$ irreducible submodules.
With the limit raised to $10^5$, our implementation constructs a dense set for
this module in \nedit{18} minutes, but it has 69917 elements; 
if the test in \SAdjoin\ is
applied, then it constructs a dense set of \nedit{41} elements in \nedit{72} minutes.

The modules in Table~\ref{results} have too many submodules for the 
lattice to be
constructed, so we \edit{performed the following consistency check by 
random sampling}: for each module of
Loewy length at least 2, we chose 200 random submodules, each 
generated by one or two
random elements of $V$, and checked that each is invariant 
under 20 random elements of the algebra $E$.

\subsection{Application to intersection}
As we discussed in the introduction, one motivation for our work
is its potential contribution to 
constructing the intersection of two subgroups of $\GL(V)$.
We conclude with one illustrative example.
Here $V$ is a 56-dimensional space defined over $\GF(3)$,
and $G \leq \GL(V)$ has composition factors $2^{12}\, 3^{24}\, \LL_3(9)$.
The module $V$ has Loewy length 2 and 
175927969 submodules.
We construct a dense set $\cS_1$ of 65 $G$-submodules of $V$.
The closure of $G$ has composition factors 
$2^{5}\, 3^{24}\, \LL_3(9)\, \LL_4(3)$,
and has $G$ as a subgroup of index $47385$.
We take $H$ to be a random conjugate of $G$, and 
construct a dense set $\cS_2$ of 65
$H$-submodules of $V$. The stabiliser $S$ in $\GL(V)$ of $\cS_1\cup\cS_2$
has order 2 and contains $G \cap H$. Its non-trivial element lies in both
$G$ and $H$, so $S = G \cap H$. \edit{Our computations take about two minutes.
The intersection could not be computed directly using {\sc Magma}.}


\begin{thebibliography}{99}

\bibitem{BO} Peter A. Brooksbank and E.A. O'Brien.
Constructing the group preserving a system of forms,
{\it Internat. J. Algebra Comput.}, {\bf 18},
227--241, 2008.

\bibitem{Magma} W. Bosma, J. Cannon and C. Playoust.
The {\sc Magma} algebra system I:
The user language. {\it J. Symbolic Comput.} 24 (1997)
235--265.

\bibitem{Sch} Ruth Schwingel. Two matrix group algorithms with applications
to computing
the automorphism group of a finite $p$-group.
PhD thesis, Queen Mary, University of London, 2000.

\bibitem{Handbook} Derek F.\ Holt, Bettina Eick and Eamonn A.\ O'Brien.
Handbook of Computational Group Theory.
CRC Press, 515 pages, 2005.

\bibitem{GITPAGE}
C.R.\ Leedham-Green and E.A.\ O'Brien.
Constructing dense sets of submodules.
\url{https://github.com/eamonnaobrien/dense-submodules}.

\bibitem{Czedli}
G\'abor Cz\'edli.
Generating subspace lattices, their direct products, and their 
direct powers.
{\it Acta Sci. Math. $($Szeged$)$} 91 (2025), 23--55.

\end{thebibliography}
\end{document}